\documentclass[12pt,a4paper]{article}

\usepackage[a4paper,margin=1in]{geometry}
\usepackage[T1]{fontenc}
\usepackage[utf8]{inputenc}
\usepackage{lmodern}
\usepackage{microtype}
\usepackage{amsmath,amssymb,amsthm,mathtools}
\usepackage{enumitem}
\usepackage[colorlinks=true,linkcolor=blue,citecolor=blue,urlcolor=blue]{hyperref}
\usepackage[nameinlink,noabbrev]{cleveref}
\usepackage{verbatim}
\numberwithin{equation}{section}

\newtheorem{theorem}{Theorem}[section]
\newtheorem{conjecture}[theorem]{Conjecture}
\newtheorem{proposition}[theorem]{Proposition}
\newtheorem{lemma}[theorem]{Lemma}

\newtheorem{corollary}[theorem]{Corollary}
\newtheorem{definition}[theorem]{Definition}

\crefname{theorem}{Theorem}{Theorems}
\crefname{conjecture}{Conjecture}{Conjectures}
\crefname{proposition}{Proposition}{Propositions}
\crefname{lemma}{Lemma}{Lemmas}
\crefname{claim}{Claim}{Claims}
\crefname{corollary}{Corollary}{Corollaries}
\crefname{definition}{Definition}{Definitions}
\crefname{remark}{Remark}{Remarks}
\crefname{equation}{Equation}{Equations}
\crefname{section}{Section}{Sections}

\newcommand{\N}{\mathcal N}
\newcommand{\cP}{\mathcal P}
\newcommand{\ex}{\operatorname{ex}}

\newcommand{\eps}{\varepsilon}

\title{The maximum number of $C_{2k}$ in $C_3$-free planar graphs}

\author{
Hongyi Lou\thanks{
Academy of Mathematics and Systems Science, Chinese Academy of Sciences, Beijing, China, and University of Chinese Academy of Sciences, Beijing, China.
Email: \texttt{louhongyi20@mails.ucas.ac.cn} (H. Lou),
\texttt{songxinzhe@amss.ac.cn} (X. Song),
\texttt{yangy@amss.ac.cn} (G. Yan).
}
\and Xinzhe Song\footnotemark[1]
\and Guiying Yan\footnotemark[1]
\and Qiang Zhou\thanks{
Foundation Science Education Center, Hangzhou City University, Hangzhou, China.
Email: \texttt{zhouqiang@hzcu.edu.cn} (Q. Zhou).
}
}

\date{}

\begin{document}
\maketitle

\begin{abstract}
The generalized planar Tur\'an number $\ex_{\cP}(n,H,F)$ is the maximum number of copies of $H$ in an $n$-vertex $F$-free planar graph. In this paper, we determine the exact value of $\ex_{\cP}(n,C_{2k},C_3)$ for every fixed $k\ge 3$ and sufficiently large $n$, and characterize all extremal graphs. We show that the extremal graphs belong to a family of balanced blow-up constructions, with the optimal cyclic arrangements of the class sizes determined explicitly. Our result solves the extremal problem proposed by Gy\H{o}ri and Hama Karim.
\end{abstract}


\section{Introduction}

The planar Tur\'an problem is a natural extension of the classical Tur\'an problem in which the host graph is required to be planar. For a fixed graph $F$, the planar Tur\'an number $\ex_{\cP}(n,F)$ is the maximum number of edges in an $n$-vertex $F$-free planar graph, where $F$-free means containing no $F$ as a subgraph. Wang and Lih~\cite{WANG2007111} first studied the maximum number of edges in planar graphs without $4$-cycles and $5$-cycles in 2007, while Dowden~\cite{Dowden2016} systematically introduced the notion of planar Tur\'an numbers and reproved the related results in 2016.  Since then, planar Tur\'an numbers have been studied for various forbidden graphs, including cycles~\cite{ghosh2022c6,shi2025planar,győri2023c7,daniel2022counterexample,lan2022improved,gyHori2024new,shi2025dense}, paths~\cite{lan2019shortpaths,lan2021planar}, and unions of cycles~\cite{lan2019hfree,fang2024,lan2024planar,li2024,li2025planarturannumberdisjoint,SONG2026102}.

A natural generalization is to maximize the number of copies of a fixed graph $H$, rather than the number of edges. For two graphs $G$ and $H$, let $\N(G,H)$ denote the number of copies of $H$ in $G$. Given two graphs $H$ and $F$, the generalized planar Tur\'an number $\ex_{\cP}(n,H,F)$ is the maximum number of copies of $H$ in an $n$-vertex $F$-free planar graph~\cite{gyHori2021generalized}. In particular, the planar Tur\'an number is a special case by taking $H=K_2$. Generalized planar Tur\'an problems have attracted increasing attention, especially when the graph being counted is a path or a cycle~\cite{CoxMartin2022,COX2023113245}. In this paper, we study $\ex_{\cP}(n,C_{2k},C_3)$, the maximum number of copies of an even cycle in a triangle-free planar graph.

Cox and Martin~\cite{CoxMartin2022} developed a weighted graph approach to counting subgraphs in planar graphs. In particular, they determined asymptotically the maximum numbers of $C_6$ and $C_8$, and conjectured that the maximum number of copies of $C_{2k}$ in an $n$-vertex planar graph is $(n/k)^k+o(n^k)$ for every fixed $k\ge3$. This conjecture was subsequently proved by Lv, Gy\H{o}ri, He, Salia, Tompkins, and Zhu~\cite{LvEtAl2024}. Since the standard construction attaining this asymptotic bound is bipartite, the same asymptotic result holds for triangle-free planar graphs. More recently, Gy\H{o}ri and Hama Karim~\cite{GYORI202650} determined the exact generalized planar Tur\'an numbers of $C_4$, $C_5$, and $C_6$ under the triangle-free restriction, together with the corresponding extremal graphs. They also proposed the following conjecture for even cycles.

\begin{conjecture}[Gy\H{o}ri and Hama Karim, Conjecture 5.1(1)]\label{conj:gyori-hama-karim}
Let $k\ge2$ be fixed and $n$ be sufficiently large. Let $\mathcal G_{\mathrm{even}}$ denote the family of graphs obtained by blowing up alternating vertices of $C_{2k}$ into independent sets of sizes as equal as possible and adding two vertices adjacent to all the remaining $k$ vertices. Then
\[
\ex_{\cP}(n,C_{2k},C_3)
=\max_{H\in\mathcal G_{\mathrm{even}}}\N(H,C_{2k}).
\]
\end{conjecture}

In this paper, we resolve the extremal problem posed by Gy\H{o}ri and Hama Karim for every fixed $k\ge3$. We show that every sufficiently large extremal graph belongs to their proposed family of balanced blow-up graphs and determine precisely which cyclic arrangements are extremal. For nonnegative integers $a_1,\ldots,a_k$, let $T(a_1,\ldots,a_k)$ be the graph with pairwise disjoint vertex sets $U=\{u_1,\ldots,u_k\}$, $Z=\{z_1,z_2\}$, and $A_1,\ldots,A_k$, where $|A_i|=a_i$. Each vertex of $A_i$ is adjacent to $u_i$ and $u_{i+1}$, while both vertices of $Z$ are adjacent to every vertex of $U$. There are no other edges, and all indices are taken modulo $k$. The resulting graph is triangle-free and planar, with $k+2+\sum_{i=1}^k a_i$ vertices. Our main result is as follows.

\begin{theorem}\label{thm:main}
Fix an integer $k\ge3$. For all sufficiently large $n$, write 
\[
n-k-2=kq+s,\qquad 0\le s<k.
\]
An $n$-vertex triangle-free planar graph $G$ is extremal for the number of copies of $C_{2k}$ if and only if $G\cong T(a_1,\ldots,a_k)$, where $a_i\in\{q,q+1\}$ for every $i$, exactly $s$ of the $a_i$ are equal to $q+1$, and $\left|\{i\in[k]:a_i=a_{i+1}=q+1\}\right|
=\max\{0,2s-k\}.$
\end{theorem}

The remainder of the paper is organized as follows. Section~2 introduces notation and preliminary results. In Section~3, we establish a weighted stability result and use it to obtain a structural decomposition of extremal graphs. Section~4 estimates the contributions of cycles that deviate from the main pattern of the proposed construction. In Section~5, we combine these estimates with planar incidence bounds to establish the existence of exactly two common neighbors, as in the proposed construction. Finally, Section~6 determines the exact structure of extremal graphs and obtains the extremal value by optimizing the class sizes and their cyclic arrangements.

\section{Preliminaries}

In this section, we give some notation and lemmas. All graphs considered in this paper are simple and finite, which means each graph contains neither parallel edges nor self-loops of finite vertices.
We denote a graph by $G=(V(G),E(G))$ where $V(G)$ is the set of vertices and $E(G)$ is the set of edges. We refer to a planar embedding of a planar graph as \emph{plane graph}.
For any subset $S,T\subseteq V(G)$, the subgraph induced by $S$ is denoted by $G[S]$. The bipartite subgraph induced by $S$ and $T$ is denoted by $G[S,T]$, where two parts are independent sets with $|S|$ vertices and $|T|$ vertices, respectively.
Denote $e(S,T)$ the number of edges between $S$ and $T$.
We denote by $G\setminus S$ the subgraph induced by $V(G)\setminus S$. If $S=\{v\}$, then we simply write $G\setminus v$.
For each vertex $v\in V(G)$, let $N_G(v)$ be the set of vertices adjacent to $v$ in $G$ and $\deg(v)$ be the number of vertices adjacent to $v$ in $G$, $\deg(v)$ is also called the \emph{degree} of the vertex $v$.
If $X\subseteq V(G)$ and $v\in V(G)$, we write $N_X(v)=N_G(v)\cap X$.
If $x,y\in V(G)$, write $\deg_G(x,y)=|N_G(x)\cap N_G(y)|$.
When the ambient graph is clear, the subscript $G$ will be omitted.
Throughout the paper, all constants denoted by $C_k$,
$O_k(\cdot)$, or $o(\cdot)$ may depend on $k$, but not on $n$. All cyclic indices are taken modulo $k$.
For more undefined notation, please refer to~\cite{graph-theory}.

Now we prove some useful lemmas, including estimates on high-degree vertices and estimates on paths and walks in graphs.
\begin{lemma}\label{lem:high-codegree}
Let $G$ be an $n$-vertex planar graph, and let $\eta>0$. Define $X=\{v\in V(G):\deg_G(v)\ge \eta n\}$. Then $|X|\le 6/\eta$.
Furthermore,
$$
\sum_{\{x,y\}\subseteq X}\deg_G(x,y) \le n+O_\eta(1).
$$
\end{lemma}

\begin{proof}
The degree bound gives $\eta n |X| \le \sum_{x\in X}\deg_G(x) \le 2|E(G)| \le 6n $, so $|X|\le6/\eta$.

For each pair $\{x,y\}\in\binom{X}{2}$, put $S_{\{x,y\}}=N_G(x)\cap N_G(y)$.
Then
$$
\sum_{\{x,y\}\subseteq X}\deg_G(x,y)=\sum_{\{x,y\}\in\binom{X}{2}}|S_{\{x,y\}}|.
$$
Since $\bigcup_{\{x,y\}} S_{\{x,y\}}\subseteq V(G)$, the Bonferroni inequality gives
$$
n
\ge
\left|\bigcup_{\{x,y\}}S_{\{x,y\}}\right|
\ge
\sum |S_{\{x,y\}}|-\sum_{\{x_1,y_1\},\{x_2,y_2\}}|S_{\{x_1,y_1\}}\cap S_{\{x_2,y_2\}}|.
$$
As $\{x_1,y_1\}\ne \{x_2,y_2\}$, then $\{x_1,y_1\}\cup \{x_2,y_2\}$ contains at least three vertices of $X$. If $|S_{\{x_1,y_1\}}\cap S_{\{x_2,y_2\}}|\ge3$, then three vertices of $\{x_1,y_1\}\cup \{x_2,y_2\}$ and three vertices of $|S_{\{x_1,y_1\}}\cap S_{\{x_2,y_2\}}|\ge3$ span a $K_{3,3}$, contradiction! Hence $|S_{\{x_1,y_1\}}\cap S_{\{x_2,y_2\}}|\le2$ for all $\{x_1,y_1\}\ne \{x_2,y_2\}$, and therefore
$$
\sum |S_{\{x,y\}}| \le n+2\binom{\binom{|X|}{2}}{2}\le n+O_\eta(1).
$$
Using $|X|\le6/\eta$ gives the final estimate.
\end{proof}

\begin{lemma}\label{lem:path-count}
Let $G$ be a graph with $m$ edges. For every integer $r\ge1$, $\N(G,P_{2r})\le {(2m)^r}/{2}$.
\end{lemma}

\begin{proof}
Count oriented copies of the path $P_{2r}$ with vertices
$p_1,p_2,\ldots,p_{2r}$ in this order.  Consider the possible choices of the even
vertices $p_2,p_4,\ldots,p_{2r}$, say $v_1,\ldots,v_r$.
$p_1$ has at most $\deg(v_1)$ choices, and $p_{2i+1}$ has at most $\deg(v_i,v_{i+1})\le\deg(v_{i+1})$ choices.
Thus, the number of oriented paths is at most
$$
\sum_{v_1,\ldots,v_r\in V(G)}\prod_{i=1}^r \deg(v_i)\le
\left(\sum_{v\in V(G)}\deg(v)\right)^r=(2m)^r.
$$
Each unoriented path is counted twice, so the claim follows.
\end{proof}

\begin{lemma}\label{lem:fixed-endpoint-walk}
Let $L$ be a graph with $m$ edges. For fixed vertices $x,y$ and an integer $\ell\ge1$, the number of $x$--$y$ walks of length $\ell$ is at most $(2m)^{\ell/2}$.
\end{lemma}

\begin{proof}
Let $A$ be the adjacency matrix of $L$.  The number of $x$--$y$ walks of length $\ell$ is
$(A^\ell)_{xy}$.  Since $A$ is symmetric,
$$
        (A^\ell)_{xy}\le \|A^\ell\|_2 =\|A\|_2^\ell.
$$
Moreover, $ \|A\|_2^2\le \operatorname{tr}(A^2)=2m$. Combining these inequalities proves the lemma.
\end{proof}

\begin{lemma}[\cite{GYORI202650,LvEtAl2024}]\label{lem:asymptotic-value}
For fixed $k\ge3$, $\ex_{\cP}(n,C_{2k},C_3)=\frac{n^k}{k^k}+o(n^k)$.
\end{lemma}

\section{\texorpdfstring{Cox--Martin-type reduction and weighted stability}{Cox--Martin-type reduction and weighted stability}}

\subsection{The auxiliary weighted graph}

We first refine the auxiliary weighted-graph reduction of Cox and Martin~\cite{CoxMartin2022}. Let $G$ be a graph and $X\subseteq V(G)$. Define that $Z_X=\{v\in V(G)\setminus X:|N_G(v)\cap X|\ge3\}$.
For each $\{x,y\}\in\binom{X}{2}$, define that $B_{xy}=\bigl(N_G(x)\cap N_G(y)\bigr)\setminus(X\cup Z_X)$, and easy to see that $B_{xy}$ are pairwise disjoint.

Let $H=H_G(X)$ be the complete graph on vertex set $X$, and put $M=\sum_{\{x,y\}\in\binom X2}|B_{xy}|$. If $M>0$, define $w(xy)=\frac{|B_{xy}|}{M}$, Thus $\sum_{e\in E(H)}w(e)=1$. If $M=0$, the weighted is understood to be zero. For any finite graph $H$ with a nonnegative weighting $w$, write $\beta(w,C_k)=\sum_{\substack{C\subseteq H\\ C\cong C_k}}\prod_{e\in E(C)}w(e)$.

For a $2k$-cycle $C$ in $G$, we say it is \emph{$B_{xy}$-represented} if there is a $k$-cycle $x_1x_2\cdots x_kx_1$ in $H$, and vertices $b_i\in B_{x_ix_{i+1}}$ such that $C=x_1b_1x_2b_2\cdots x_kb_kx_1.$ And we say it is $Z_X$-\emph{exceptional} if there is a $k$-cycle $x_1x_2\cdots x_kx_1$ in $H$ and vertices $b_i\in B_{x_ix_{i+1}}\cup Z_X$ such that $C=x_1b_1x_2b_2\cdots x_kb_kx_1$
and $b_i\in Z_X$ for at least one $i\in[k]$.

\begin{lemma}\label{lem:exceptional-reduction}
Fix $k\ge3$. For every $\alpha>0$ there exists $n_0$ such that the
following holds for every $n$-vertex planar graph $G$ with $n\ge n_0$.
There is a set $X\subseteq V(G)$ with
\(
 |X|+|Z_X|=O_{k,\alpha}(1)
\)
such that all but at most $\alpha n^k$ copies of $C_{2k}$ are either
$B_{xy}$-represented or $Z_X$-exceptional. The total number of
$Z_X$-exceptional copies is $O_{k,\alpha}(n^{k-1})$. We can then obtain the following bound,
\[
 \N(G,C_{2k})
 \le M^k\beta(w,C_k)+O_{k,\alpha}(n^{k-1})+\alpha n^k,
\]
where the weighted term is interpreted as zero when $M=0$.
\end{lemma}

\begin{proof}
Let $\eta:= \eta(k,\alpha)>0$ be sufficiently small and put $X=\{v\in V(G):\deg_G(v)\ge\eta n\}$. By Lemma~\ref{lem:high-codegree}, $|X|\le6/\eta$. In the following estimates, we count ordered copies
$(v_1,\ldots,v_{2k})$ of $C_{2k}$. Each unlabeled copy corresponds to $4k$ such orderings.

 We call an ordered copy $(v_1,\ldots,v_{2k})$ of $C_{2k}$ is \emph{admissible} if all vertices
in either parity class belong to $X$, \emph{non-admissible}
otherwise.We can easily know that every non-admissible copy has one of
the following two properties:
\begin{enumerate}[label=(\alph*)]
\item there exist positions at distance $2$ both occupied by vertices of
$X$;
\item there exist positions at distance $3$ both occupied by vertices
outside $X$.
\end{enumerate}
By the argument in the proof of Cox and Martin
\cite[Lemma~2.5, Claims~2.16 and~2.17]{CoxMartin2022}, applied with
$m=k$, $C=3$, and $\varepsilon=\eta$, the number of non-admissible
copies is
\(
 O_k(\eta n^k)+O_{k,\eta}(n^{k-1}).
\)
Indeed, their classes $\mathrm{Big}$ and $\mathrm{Small}$ correspond
respectively to alternatives (a) and (b) above; the planar estimates
required in their argument are supplied here by
Lemmas~\ref{lem:high-codegree} and~\ref{lem:path-count}.
Choose $\eta=\eta(k,\alpha)>0$ sufficiently small and then $n_0$
sufficiently large so that the number of non-admissible copies is at
most $\alpha n^k/2$.

Now consider an admissible copy, choosing an alternating class contained
in $X$. The number of such copies for which the other alternating class
also contains a vertex of $X$ is $O_{k,\eta}(n^{k-1})$: since $|X|\le6/\eta$, the core
vertices and the additional vertex of $X$ have only $O_{k,\eta}(1)$
choices, and other positions, at most $k-1$, have at most $n$ choices.
Increasing $n_0$ if necessary, this family has size at most
$\alpha n^k/2$.

For every remaining admissible copy, is either $B_{xy}$-represented or $Z_X$-exceptional. Every triple of vertices in $X$ has at most two common neighbors; otherwise,
there would exist a $K_{3,3}$. Therefore $|Z_X|\le2\binom{|X|}{3}=O_\eta(1)=O_{k,\alpha}(1)$.
So the number of $Z_X$-exceptional copies is $O_{k,\alpha}(n^{k-1})$: the core in $X$ and an exceptional position and vertex have $O_{k,\alpha}(1)$ choices, while the other at most
$k-1$ intermediate positions have at most $n$ choices.

As for $B_{xy}$-represented, for a fixed $k$-cycle $x_1x_2\cdots x_kx_1$ in $H$, the number
of represented copies with this core is at most $\prod_{i=1}^k|B_{x_ix_{i+1}}|
 =M^k\prod_{i=1}^kw(x_ix_{i+1}).$ Summing over all $k$-cycles of $H$ gives the displayed bound.
\end{proof}

\subsection{Weighted optimization and stability}

We apply the weighted cycle optimization theorem of
Lv--Gy\H{o}ri--He--Salia--Tompkins--Zhu~\cite[Theorem~2]{LvEtAl2024}
to the auxiliary weighted graphs obtained from Lemma~\ref{lem:exceptional-reduction}.

\begin{theorem}[~\cite{LvEtAl2024}]\label{thm:weighted}
Let $k\ge3$.  For every finite weighted graph $(H,w)$ with $\sum_{e\in E(H)}w(e)=1$, one has
$
\beta(w,C_k)\le 1/{k^k}.
$
Equality holds if and only if the positive-weight support is exactly one-$k$-cycle and every edge of that cycle has weight $1/k$.
\end{theorem}

For an edge $e\in E(H)$, define that 
\[
 \partial_e\beta_H(w)=
 \sum_{\substack{C\subseteq H,\ C\cong C_k\\ e\in E(C)}}
 \prod_{a\in E(C)\setminus\{e\}}w(a).
\]
Then we get that 
\[
\begin{aligned}
\sum_{e\in E(H)}w(e)\partial_e\beta_H(w)
&=\sum_{e\in E(H)}
\sum_{\substack{C\cong C_k\\e\in E(C)}}
\prod_{a\in E(C)}w(a)\\
&=k\sum_{C\cong C_k}\prod_{a\in E(C)}w(a)=k\beta(w,C_k).\\
\end{aligned}
\]

The next lemma yields a nearby weighting satisfying an approximate first-order optimality condition.
\begin{lemma}\label{lem:penalized-representative}
Let $k\ge3$, $H$ be a finite graph, and let $w$ be a normalized edge-weighting. Put
\(
 \varepsilon=1/{k^k}-\beta(w,C_k).
\)
If $\varepsilon>0$, then there is a normalized edge-weighting
$\widetilde w$ on $H$ such that
\begin{equation}\label{eq:penalized-distance}
 \|\widetilde w-w\|_1\le \sqrt{\varepsilon},
 \qquad
 \beta(\widetilde w,C_k)\ge\beta(w,C_k),
\end{equation}
and, for every $e,f\in E(H)$ with $\widetilde w(e)>0$,
\begin{equation}\label{eq:approx-kkt}
 \partial_f\beta_H(\widetilde w)
 \le
 \partial_e\beta_H(\widetilde w)+2\sqrt{\varepsilon}.
\end{equation}
\end{lemma}

\begin{proof}
Set $\lambda=\sqrt{\varepsilon}$ and consider, on the compact simplex
\[
 \mathcal W(H)=
 \left\{z:E(H)\to\mathbb R_{\ge0}:
 \sum_{e\in E(H)}z(e)=1\right\},
\]
the continuous functional
\(
 \Phi(z)=\beta(z,C_k)-\lambda\|z-w\|_1.
\)
Choose a maximizer $\widetilde w$ of $\Phi$. Since
$\Phi(\widetilde w)\ge\Phi(w)=\beta(w,C_k)$ and
$\beta(\widetilde w,C_k)\le1/k^k$ by
Theorem~\ref{thm:weighted}, we have
\[
 \lambda\|\widetilde w-w\|_1
 \le
 \frac1{k^k}-\beta(w,C_k)=\varepsilon.
\]
This proves \eqref{eq:penalized-distance}.

Fix $e,f\in E(H)$ with $\widetilde w(e)>0$. For
$0<t\le\widetilde w(e)$ put
\(
 z_t=\widetilde w-t\mathbf 1_e+t\mathbf 1_f.
\)
Then we get :
\begin{equation}\label{eq:two-edge-expansion}
 \beta(z_t,C_k)-\beta(\widetilde w,C_k)
 =
 t\bigl(
 \partial_f\beta_H(\widetilde w)
 -
 \partial_e\beta_H(\widetilde w)
 \bigr)
 -
 t^2Q_{ef}(\widetilde w),
\end{equation}
where
\[
 Q_{ef}(\widetilde w)=
 \sum_{\substack{C\subseteq H,\ C\cong C_k\\ e,f\in E(C)}}
 \prod_{a\in E(C)\setminus\{e,f\}}\widetilde w(a)
 \ge0.
\]
The maximality of $\widetilde w$ and the triangle inequality give
\[
 \beta(z_t,C_k)-\beta(\widetilde w,C_k)
 \le
 \lambda\bigl(
 \|z_t-w\|_1-\|\widetilde w-w\|_1
 \bigr)
 \le 2\lambda t.
\]
Combining this with \eqref{eq:two-edge-expansion}, we prove \eqref{eq:approx-kkt}.
\end{proof}

For a weighted graph $(F,w)$, let $W(F)=\sum_{e\in E(F)}w(e),
d_F^w(v)=\sum_{u:\,uv\in E(F)}w(uv)$

For $r\ge 2$ and $x,y\in V(F)$,  we define that
\[
p_F(r,x,y)
=
\sum_{\substack{P \ \text{is a} \ x\text{--}y
\text{ path in }F\\ |V(P)|=r}}
\prod_{e\in E(P)}w(e),
\]
and $p_F(r,y)=\sum_{x\in V(F)}p_F(r,x,y).$

To exploit the approximate optimality condition, we examine the weighted paths
joining the endpoints of a maximum-weight edge. The following estimates provide
the path bounds needed for the subsequent stability analysis.

\begin{lemma}\label{lem:greedy-endpoint-estimate}
Let $k\ge3$, and let $(H,w)$ be a finite weighted graph with
$\sum_{e\in E(H)}w(e)=1$.  Let $e_0=v_0v_1$ be the edge with maximum
weight $a=w(e_0)>0$, and put $F_1=H-e_0$.  Suppose that
$p_{F_1}(k,v_1,v_0)>0$.  Then one can choose distinct vertices
$v_2,\ldots,v_{k-1}$ so that, with
\[
 F_i=F_1-\{v_1,\ldots,v_{i-1}\}\qquad(1\le i\le k-1)
\]
and
\[
 q_i=d^{\,w}_{F_i}(v_i)\qquad(1\le i\le k-2),
\]
the following estimates hold.
\begin{enumerate}[label=\textup{(\roman*)}]
\item For every $1\le t\le k-1$,
\[
 p_{F_1}(k,v_1,v_0)
 \le
 \left(\prod_{i=1}^{t-1}q_i\right)
 p_{F_t}(k-t+1,v_t,v_0),
\]
\item If $\sum_{i=1}^{k-2}q_i\le (k-2)/k$, then
\[
 p_{F_1}(k,v_1,v_0)
 \le
 \left(
 \frac{\sum_{i=1}^{k-2}q_i}{k-2}
 \right)^{k-2}a.
\]
\item If $t\in\{1,\ldots,k-2\}$ is the first index for which
$\sum_{i=1}^{t}q_i>t/k$, then
\[
 p_{F_1}(k,v_1,v_0)
 \le
 \left(
 \frac{\sum_{i=1}^{t-1}q_i}{t-1}
 \right)^{t-1}
 a
 \left(
 \frac{W(F_{t+1})}{k-t-1}
 \right)^{k-t-1},
\]
with the first factor interpreted as $1$ when $t=1$.  Consequently,
\[
 p_{F_1}(k,v_1,v_0)
 \le
 \frac1{k^{t-1}}
 \left(
 \frac{a+W(F_{t+1})}{k-t}
 \right)^{k-t}
 <
 \frac1{k^{k-1}}.
\]
\end{enumerate}
\end{lemma}

\begin{proof}
This is the path-decomposition part of the proof of
Lv--Gy\H{o}ri--He--Salia--Tompkins--Zhu~\cite[Theorem~2]{LvEtAl2024},
rewritten in the present notation, for a weighted graph whose non-edges are assigned weight zero.

More precisely, part (i) is \cite[Lemma~3]{LvEtAl2024}, with
\[
G_1=F_1,\qquad G_i=F_i,\qquad
f_{G_i}(r,x,y)=p_{F_i}(r,x,y),
\qquad
d_{G_i}(v_i)=q_i.
\]
The one-ended path estimate used there is
\cite[Lemma~4]{LvEtAl2024}, which in the present notation states that
\[
 p_L(r,y)\le\left(\frac{W(L)}{r-1}\right)^{r-1}.
\]

Parts (ii) and (iii) are respectively Case 1 and Case 2 in the concluding argument of the proof of \cite[Theorem~2]{LvEtAl2024}. The assumption that \(e_0\) has maximum weight gives
\(
w(v_{k-1}v_0)\le a
\)
in Case 1 and
\(
w(v_tu)\le a
\)
in Case 2. Finally, the edge sets counted by \(e_0,q_1,\dots,q_t\) and \(F_{t+1}\) partition the total edge weight, so \(a+W(F_{t+1})=1-\sum_{i=1}^tq_i\). Substituting these identifications into the two cases in the proof of
\cite[Theorem~2]{LvEtAl2024} gives exactly (ii) and (iii).
\end{proof}

The next lemma shows that near equality forces the weight to concentrate on
a single path.

\begin{lemma}\label{lem:path-stability}
Fix an integer $r\ge2$ and a real number $A>0$. Let $(F_j,w_j)$ be a
sequence of finite weighted graphs, with distinguished vertices
$x_j,y_j$, such that
\begin{equation}\label{eq:path-stability-assumptions}
 W(F_j)\longrightarrow(r-1)A,
 \qquad
 \max_{e\in E(F_j)}w_j(e)\le A+o(1),
\end{equation}
and
\begin{equation}\label{eq:path-stability-near-equality}
 p_{F_j}(r,x_j,y_j)\longrightarrow A^{r-1}.
\end{equation}
Then there is a simple $x_j$--$y_j$ path $P_j$ on $r$ vertices such
that
\begin{equation}\label{eq:path-stability-conclusion}
 \sum_{e\in E(P_j)}|w_j(e)-A|
 +
 \sum_{e\in E(F_j)\setminus E(P_j)}w_j(e)
 \longrightarrow0.
\end{equation}
\end{lemma}

\begin{proof}
We argue by induction on $r$. The case $r=2$ is immediate, since $p_{F_j}(2,x_j,y_j)=w_j(x_jy_j)$.
Assume $r\ge3$. Put
\(
 a_j=d^{\,w_j}_{F_j}(x_j),
 F'_j=F_j-x_j,
 W'_j=W(F'_j)=W(F_j)-a_j.
\)
Applying the standard weighted path bound \cite[Lemma~4]{LvEtAl2024} gives
\begin{align}
 p_{F_j}(r,x_j,y_j)
 =
 \sum_{u\in N_{F_j}(x_j)}
 w_j(x_ju)\,p_{F'_j}(r-1,u,y_j)
 \le
 a_j\left(\frac{W'_j}{r-2}\right)^{r-2}
 \le
 \left(\frac{W(F_j)}{r-1}\right)^{r-1}.
 \label{eq:path-stability-chain}
\end{align}
The last inequality is weighted AM--GM. Its right side tends to $A^{r-1}$ by \eqref{eq:path-stability-assumptions}, while the left side has the same limit by \eqref{eq:path-stability-near-equality}. The AM--GM inequality is uniformly strict away from its unique
maximizing ratio, and hence
\begin{equation}\label{eq:path-stability-masses}
 a_j\longrightarrow A,
 \qquad
 W'_j\longrightarrow(r-2)A.
\end{equation}

Choose $u_j\in N_{F_j}(x_j)$ for which
$p_{F'_j}(r-1,u_j,y_j)$ is maximum. The first inequality in
\eqref{eq:path-stability-chain}, together with
\eqref{eq:path-stability-masses}, implies
\(
 p_{F'_j}(r-1,u_j,y_j)\longrightarrow A^{r-2}.
\)
The induction hypothesis, applied to $F'_j$, gives a simple
$u_j$--$y_j$ path $Q_j$ on $r-1$ vertices such that
\begin{equation}\label{eq:path-stability-induction}
 \sum_{e\in E(Q_j)}|w_j(e)-A|
 +
 \sum_{e\in E(F'_j)\setminus E(Q_j)}w_j(e)
 \longrightarrow0.
\end{equation}

Let
\(
 L_j=E(F'_j)\setminus E(Q_j),
 \ell_j=\sum_{e\in L_j}w_j(e)=o(1).
\)
If $u\ne u_j$, then every simple $u$--$y_j$ path on $r-1$ vertices
uses an edge of $L_j$. Consequently, for a constant $C_r$ depending only on $r$,
\[
 p_{F'_j}(r-1,u,y_j)=o(1),
\]
Returning to \eqref{eq:path-stability-chain}, we get
\(
A^{r-1}+o(1)=w_j(x_ju_j)\bigl(A^{r-2}+o(1)\bigr)+o(1)
\),
which proves $w_j(x_ju_j)\longrightarrow A$. Since
$a_j\to A$, the total weight of all other edges incident with $x_j$
is $o(1)$. Combining the edge $x_ju_j$ with $Q_j$ now gives

\end{proof}

Fix $k\ge3$. For a total-mass-one edge-weighting $w$ on a finite graph
$H$, define
\[
\Delta_k(H,w)=
\inf_C\left(
\sum_{e\in E(C)}\left|w(e)-\frac1k\right|
+
\sum_{e\in E(H)\setminus E(C)}w(e)
\right),
\]
where the infimum is over all $k$-cycles $C$ in $H$. If $H$ contains
no $k$-cycle, put $\Delta_k(H,w)=1$.

We now combine the approximate first-order optimality condition with the stability
of weighted paths. The next lemma shows that a nearly optimal weighting must be concentrated
around a single $k$-cycle.

\begin{lemma}[Near-critical equality tracing]\label{lem:near-critical-tracing}
Fix $k\ge3$. Let $(H_j,z_j)$ be a sequence of finite weighted graphs
with
\(
 \sum_{e\in E(H_j)}z_j(e)=1,
 \beta(z_j,C_k)\longrightarrow 1/{k^k}
\).
Suppose that there are numbers $\eta_j\to0$ such that
\begin{equation}\label{eq:sequential-kkt}
 \partial_f\beta_{H_j}(z_j)
 \le
 \partial_e\beta_{H_j}(z_j)+\eta_j
\end{equation}
whenever $z_j(e)>0$ and $f\in E(H_j)$. Then
\[
 \Delta_k(H_j,z_j)\longrightarrow0.
\]
\end{lemma}

\begin{proof}
Put
\(
 b_j=\beta(z_j,C_k),
 \mu_j=\max_{f\in E(H_j)}
 \partial_f\beta_{H_j}(z_j)
\).
By \eqref{eq:sequential-kkt}, every positive-weight edge $e$ satisfies
\(
\mu_j-\eta_j\le\partial_e\beta_{H_j}(z_j)\le\mu_j.
\)
This yields
\begin{equation}\label{eq:mu-limit}
 k b_j\le\mu_j\le k b_j+\eta_j,
 \qquad
 \partial_e\beta_{H_j}(z_j)
 =\frac1{k^{k-1}}+o(1)
\end{equation}
uniformly over the positive-weight edges $e$. Moreover,
\[
 z_j(e)\partial_e\beta_{H_j}(z_j)
 =
 \sum_{\substack{C\cong C_k\\e\in E(C)}}
 \prod_{a\in E(C)}z_j(a)
 \le \beta(z_j,C_k)= b_j,
\]
and hence
\begin{equation}\label{eq:max-edge-upper}
 \max_e z_j(e)\le\frac1k+o(1).
\end{equation}

Choose a maximum-weight edge
\(
e_j=v_{j,0}v_{j,1}, a_j=z_j(e_j)
\),
and let $F_{j,1}=H_j-e_j$. \eqref{eq:mu-limit} gives
\begin{equation}\label{eq:maximum-edge-derivative}
 p_{F_{j,1}}(k,v_{j,1},v_{j,0})
 =
 \partial_{e_j}\beta_{H_j}(z_j)
 =
 \frac1{k^{k-1}}+o(1).
\end{equation}

Apply Lemma~\ref{lem:greedy-endpoint-estimate} to $(H_j,z_j)$ and to the
maximum-weight edge $e_j=v_{j,0}v_{j,1}$. This gives distinct vertices
$v_{j,2},\ldots,v_{j,k-1}$. Put $F_{j,i}=F_{j,1}-\{v_{j,1},\ldots,v_{j,i-1}\}$ and $q_{j,i}=d^{\,z_j}_{F_{j,i}}(v_{j,i})$.

For every $1\le t\le k-1$, we give the decomposition as follow:
\begin{equation}\label{eq:greedy-chain}
 \partial_{e_j}\beta_{H_j}(z_j)
 \le
 \left(\prod_{i=1}^{t-1}q_{j,i}\right)
 p_{F_{j,t}}(k-t+1,v_{j,t},v_{j,0}).
\end{equation}

Either
\(
 \sum_{i=1}^{k-2}q_{j,i}\le {(k-2)}/{k}
\)
for every $j$, or the reverse inequality holds for every $j$ and the
first index $t$ for which
\(
 \sum_{i=1}^{t}q_{j,i}>\ t/k
\)
is constant.

In the first case, the terminal form of \eqref{eq:greedy-chain},
AM--GM, and the maximality of $a_j$ give
\[
 \frac1{k^{k-1}}+o(1)
 \le
 \left(
 \frac{\sum_{i=1}^{k-2}q_{j,i}}{k-2}
 \right)^{k-2}
 z_j(v_{j,k-1}v_{j,0})
 \le
 \frac1{k^{k-2}}a_j.
\]
Together with \eqref{eq:max-edge-upper}, this implies
$a_j\to1/k$ along the chosen subsequence.

In the second case, Lemma~\ref{lem:greedy-endpoint-estimate} gives
\begin{align}
 \partial_{e_j}\beta_{H_j}(z_j)
 \le
 \left(
 \frac{\sum_{i=1}^{t-1}q_{j,i}}{t-1}
 \right)^{t-1}
 a_j
 \left(
 \frac{W(F_{j,t+1})}{k-t-1}
 \right)^{k-t-1}
 \le
 \frac1{k^{t-1}}
 \left(
 \frac{a_j+W(F_{j,t+1})}{k-t}
 \right)^{k-t}
 <
 \frac1{k^{k-1}},
 \label{eq:second-case-bound}
\end{align}
where the first factor is interpreted as $1$ when $t=1$. Here
\(
 a_j+W(F_{j,t+1})
 =1-\sum_{i=1}^{t}q_{j,i}
 <(k-t)/{k}
\).
Since the left side of \eqref{eq:second-case-bound} tends to
$1/k^{k-1}$, all inequalities in the chain are asymptotically equalities.
In particular,
\(
 a_j+W(F_{j,t+1})\longrightarrow {(k-t)}/{k}
\)
and equality is approached in the weighted AM--GM inequality, so
\(
 a_j-{W(F_{j,t+1})}/{(k-t-1)}\longrightarrow0.
\)
It follows that $(k-t)a_j\to(k-t)/k$, and hence $a_j\to1/k$ along
the chosen subsequence. 

We may therefore apply Lemma~\ref{lem:path-stability} to
$F_{j,1}$ with
\(
 r=k, A=\frac1k, x_j=v_{j,1}, y_j=v_{j,0}
\).
Indeed,
\(
 W(F_{j,1})=1-a_j\longrightarrow {(k-1)}/{k},
\)
every edge of $F_{j,1}$ has weight at most
$a_j=1/k+o(1)$, and
\eqref{eq:maximum-edge-derivative} is precisely the required
near-equality for the fixed-endpoint path bound. Hence there is a
simple $v_{j,1}$--$v_{j,0}$ path $P_j$ on $k$ vertices whose
$k-1$ edges all have weight $1/k+o(1)$ and which carries all but
$o(1)$ of the weight of $F_{j,1}$. Adding $e_j$ produces a
$k$-cycle $C_j$, and
\[
 \sum_{e\in E(C_j)}
 \left|z_j(e)-\frac1k\right|
 +
 \sum_{e\in E(H_j)\setminus E(C_j)}z_j(e)
 \longrightarrow0.
\]
Thus $\Delta_k(H_j,z_j)\to0$.
\end{proof}

The preceding lemma establishes stability
for sequences satisfying an approximate
first-order optimality condition.
Together with
Lemma~\ref{lem:penalized-representative},
it yields the following uniform stability
statement for arbitrary nearly optimal
weightings.

\begin{lemma}\label{lem:weighted-gap}
Fix $k\ge3$. For every $\rho>0$ there exists
$\gamma>0$ such that every finite weighted graph $(H,w)$ with
$\sum_e w(e)=1$ and $\Delta_k(H,w)\ge\rho$ satisfies
\(
 \beta(w,C_k)\le 1/{k^k}-\gamma.
\)
\end{lemma}

\begin{proof}
Suppose not. Then for some $\rho>0$ there is a sequence
$(H_j,w_j)$ with
\[
 \Delta_k(H_j,w_j)\ge\rho,
 \qquad
 \beta(w_j,C_k)\longrightarrow\frac1{k^k}.
\]
Put
\(
 \varepsilon_j=1/{k^k}-\beta(w_j,C_k)
\).
If $\varepsilon_j=0$ for some $j$, the equality statement in
Theorem~\ref{thm:weighted} gives
$\Delta_k(H_j,w_j)=0$, a contradiction. Hence, after deleting
finitely many terms, $\varepsilon_j>0$.

Apply Lemma~\ref{lem:penalized-representative} and let
$\widetilde w_j$ be the resulting weighting. Then
\[
 \|\widetilde w_j-w_j\|_1\le\sqrt{\varepsilon_j},
 \qquad
 \beta(\widetilde w_j,C_k)\longrightarrow\frac1{k^k},
\]
and \eqref{eq:sequential-kkt} holds with
$\eta_j=2\sqrt{\varepsilon_j}$. Lemma~\ref{lem:near-critical-tracing}
therefore gives
\(
 \Delta_k(H_j,\widetilde w_j)\longrightarrow0.
\)
For every fixed $k$-cycle $C$, by the triangle inequality, we get
\[
 \Delta_k(H_j,w_j)
 \le
 \Delta_k(H_j,\widetilde w_j)
 +
 \|w_j-\widetilde w_j\|_1
 \longrightarrow0,
\]
contradicting $\Delta_k(H_j,w_j)\ge\rho$.
\end{proof}

\subsection{From weighted stability back to planar graphs}

We now transfer the weighted stability
result to planar graphs. Combining the
auxiliary graph reduction with
Lemma~\ref{lem:weighted-gap}, we show
that a planar graph with nearly extremal
cycle count admits a decomposition into
a small core and large classes of common
neighbours.

\begin{theorem}\label{thm:macro-stability}
Fix $k\ge3$.  For every $\eps>0$ there exist $\delta>0$ and $n_0$ such that the following holds.  Let $G$ be an $n$-vertex planar graph with $n\ge n_0$. If
$\N(G,C_{2k})\ge \left(1/{k^k}-\delta\right)n^k$,
then there exist distinct vertices $U=\{u_1,\ldots,u_k\}$, pairwise disjoint sets $A_1,\ldots,A_k\subseteq V(G)\setminus U$, and a set $Z_0\subseteq V(G)\setminus ( U\cup A_1\cup A_2\cup \cdots \cup A_k )$ with $|Z_0|=O_{k,\eps}(1)$, such that,
$$
A_i\subseteq N_G(u_i)\cap N_G(u_{i+1}) \qquad
\left||A_i|-\frac nk\right|\le \eps n, i=1,\ldots,k.
$$
Moreover, all but at most $\eps n^k$ copies of $C_{2k}$ in $G$ are of the form $u_1b_1u_2b_2\cdots u_kb_ku_1$, where $b_i\in A_i\cup Z_0$ and $ b_i\in N_G(u_i)\cap N_G(u_{i+1}), i=1,\ldots,k$. The number of copies using at least one vertex of $Z_0$ is $O_{k,\eps}(n^{k-1})$.
\end{theorem}

\begin{proof}
Fix $\eps>0$. Choose $\rho>0$ so small that
$8\rho<\eps$ and $\rho<1/4$. Let $\gamma_0>0$ be given by Lemma~\ref{lem:weighted-gap} for $\rho$,
and choose $0<\gamma<\min\{\gamma_0,1/(2k^k)\}$. Choose $\alpha>0$, $\delta>0$, and $\tau>0$ such that
$
\alpha\le\rho,
\alpha+\delta+\tau<\gamma,
\alpha+\rho+\tau<\eps$ and $k^k(\alpha+\delta+\tau)<1-(1-2\rho)^k$.
Choose $n_0$ large enough so that Lemma~\ref{lem:exceptional-reduction} applies with parameter $\alpha$, and so that all $O_{k,\alpha}(n^{k-1})$ terms below are at most $\tau n^k$.

Let $G$ satisfy
\(
 \N(G,C_{2k})\ge\left(1/{k^k}-\delta\right)n^k.
\)
Apply Lemma~\ref{lem:exceptional-reduction} and fix the resulting set
$X$ and its associated objects $Z_X$, $B_{xy}$, $H$, and $M$.
If $M=0$, then the lemma gives
\(
 \N(G,C_{2k})\le O_{k,\alpha}(n^{k-1})+\alpha n^k
\), a contradiction.
Hence $M>0$; let $w$ be the associated weighting. The reduction gives
$$
\N(G,C_{2k})\le M^k\beta(w,C_k)+O_{k,\alpha}(n^{k-1})+\alpha n^k.
$$
Using Theorem~\ref{thm:weighted} and the choice of $n_0$,
$
\left(1/{k^k}-\delta\right)n^k
\le
{M^k}/{k^k}+(\alpha+\tau)n^k.
$
Thus,
$$
M^k\ge \left(1-k^k(\alpha+\tau+\delta)\right)n^k.
$$
By the choice of parameters,
$
(1-2\rho)n<M\le n.
$

Therefore, one obtains
$
\beta(w,C_k)\ge 1/{k^k}-\delta-\alpha-\tau.
$
Since $\delta+\alpha+\tau<\gamma$, Lemma~\ref{lem:weighted-gap} gives a $k$-cycle $C=u_1u_2\cdots u_ku_1$ in $H$, with $u_{k+1}=u_1$, such that
$$
\sum_{i=1}^k\left|w(u_iu_{i+1})-\frac1k\right| + \sum_{e\in E(H)\setminus E(C)}w(e) <\rho.
$$
Define
\(A_i=B_{u_iu_{i+1}}\) and $Z_0=Z_X$.
The $A_i$ are pairwise disjoint and satisfy $A_i\subseteq N_G(u_i)\cap N_G(u_{i+1})$. Furthermore, $|A_i|=M w(u_iu_{i+1})$, so
$$
\left||A_i|-\frac nk\right|\le M\left|w(u_iu_{i+1})-\frac1k\right|+\frac{|n-M|}{k}<3\rho n<\eps n.
$$

It remains to bound the copies not represented by this $k$-cycle. Put $p=\prod_{i=1}^k w(u_iu_{i+1})$.
Then we have:
$$
p\ge \frac1{k^k} - \sum_{i=1}^k\left|w(u_iu_{i+1})-\frac1k\right| > \frac1{k^k}-\rho.
$$
Since $\beta(w,C_k)\le1/k^k$, the total weighted contribution of $k$-cycles in $H$ different from $C$ is less than $\rho$. For each $k$-cycle $D\subseteq H$, the number of represented copies with core \(D\) is at most
\[
\prod_{xy\in E(D)}|B_{xy}|=M^k\prod_{e\in E(D)}w(e).
\]
Hence the number of $B_{xy}$-represented copies whose core is different from $C$ is at most
\[
M^k
\sum_{\substack{D\subseteq H\\D\cong C_k,\ D\ne C}}
\prod_{e\in E(D)}w(e)=M^k\left(\beta(w,C_k)-\prod_{i=1}^k w(u_i u_{i+1})\right)<\rho n^k.
\]

The $Z_X$-exceptional copies with core $C$ have the displayed form with $b_i\in A_i\cup Z_0$.  The other $Z_X$-exceptional copies, including those with a different high-degree pattern, have total size $O_{k,\alpha}(n^{k-1})$, hence at most $\tau n^k$ for $n\ge n_0$. While the discarded family has size at most $\alpha n^k$, all but at most $(\alpha+\rho+\tau)n^k<\eps n^k$ copies have the displayed form with respect to $C$ and $A_1,\ldots,A_k,Z_0$.

Finally, since $|Z_0|=O_{k,\eps}(1)$, copies of the displayed form using at least one vertex of $Z_0$ have at most $O_{k,\eps}(n^{k-1})$ possibilities.
\end{proof}

For extremal graphs, we can strengthen this conclusion by showing that the
high-degree vertices coincide with the core vertices.

\begin{lemma}
\label{lem:refined-extremal-stability}
For $k\ge3$. Let $G$ be an extremal $n$-vertex triangle-free planar graph. For sufficiently large
$n$, there exist a set $U=\{u_1,\ldots,u_k\}$, pairwise disjoint sets $A_1,\ldots,A_k$, and a set $Z_0$, such that, with $u_{k+1}=u_1$,
\[
A_i\subseteq N_G(u_i)\cap N_G(u_{i+1}),
\qquad
|A_i|=\frac nk+o(n)
\quad (i\in[k]),
\]
and
\[
Z_0=\{v\in V(G)\setminus U:
             |N_G(v)\cap U|\ge3\},
\qquad
|Z_0|\le 2\binom{k}{3}.
\]
Moreover, the sets $U,Z_0,A_1,\ldots,A_k$
are pairwise disjoint, and
\[
R=V(G)\setminus
\left(U\cup Z_0\cup\bigcup_{i=1}^k A_i\right),
\qquad |R|=o(n).
\] 
\end{lemma}

\begin{proof}
By Lemma~\ref{lem:asymptotic-value}, we have $\N(G,C_{2k})=\frac{n^k}{k^k}+o(n^k).$
Hence Theorem~\ref{thm:macro-stability}
applies to $G$ for every fixed positive
accuracy parameter, provided $n$ is
sufficiently large.

Fix $\eps>0$. Apply
Theorem~\ref{thm:macro-stability}
with parameter $\eps$, using the
construction in its proof. In particular,
for some $\eta=\eta(k,\eps)>0$, let $X=\{v\in V(G):d_G(v)\ge\eta n\}.$
The construction yields a core
$U=\{u_1,\ldots,u_k\}\subseteq X$,
pairwise disjoint sets $A_1,\ldots,A_k$,
and $Z_0=Z_X$, satisfying $\left||A_i|-\frac nk\right|
\le\eps n$. 

We claim that $X=U$. To prove this, choose $0<\eps'<\frac{\eta}{4k}.$ Apply Theorem~\ref{thm:macro-stability}
again, now with parameter $\eps'$,
to the same graph $G$. This gives a
core $U'=\{u_1',\ldots,u_k'\}$ and
pairwise disjoint sets
$A_1',\ldots,A_k'$ satisfying $A_i'\subseteq
N_G(u_i')\cap N_G(u_{i+1}')$ and $
|A_i'|\ge\frac nk-\eps'n.$
For any $v\in V(G)\setminus U'$ and
$i\in[k]$, we have $|N_G(v)\cap A_i'|\le2.$
Indeed, otherwise $v,u_i',u_{i+1}'$
would have three distinct common
neighbours in $A_i'$, yielding a
copy of $K_{3,3}$, contrary to
planarity.

Consequently, since the sets $A_i'$
are pairwise disjoint, $d_G(v)\le
\sum_{i=1}^k|N_G(v)\cap A_i'|
+n-\sum_{i=1}^k|A_i'|\le 2k+k\eps'n<\eta n$
for sufficiently large $n$.
Thus $X\subseteq U'$.
Since $U\subseteq X$ and
$|U|=|U'|=k$, it follows that $U=X=U'$.
Then $Z_0=\{v\in V(G)\setminus U: |N_G(v)\cap U|\ge3\}.$

In a planar graph, any three distinct
vertices have at most two common
neighbours, as otherwise they would
form a $K_{3,3}$. Therefore,
\[
|Z_0|
\le
\sum_{\{x,y,z\}\in\binom{U}{3}}
|N_G(x)\cap N_G(y)\cap N_G(z)|
\le 2\binom{k}{3}.
\]

Since the preceding argument holds for every
fixed $\eps>0$, and the bound on $|Z_0|$
is independent of $\eps$, a standard
diagonal argument yields a decomposition
satisfying
\[
|A_i|=\frac nk+o(n), \qquad |Z_0|\le 2\binom{k}{3}.
\]
Consequently, $|R|
=n-k-|Z_0|-\sum_{i=1}^k|A_i|
=o(n)$.
This completes the proof.

\end{proof}

\section{Cycle counting with residual vertices}
Let $G$ be an extremal $n$-vertex triangle-free planar graph. According to the Theorem~\ref{thm:macro-stability} and Lemma~\ref{lem:asymptotic-value}, we may find vertices set $U=\{u_1,\ldots,u_k\}$, pairwise disjoint sets $A_1,\ldots,A_k\subseteq V(G)\setminus\{u_1,\ldots,u_k\}$, and a set $Z_0\subseteq V(G)$ with $|Z_0|=O_{k,\eps}(1)$.

We say that $U$ is the \emph{core set}, $Z_0$ is the \emph{Marked set} and $R=V(G)\setminus(U\cup M\cup \cup_{i=1}^k A_i)$ is the \emph{residual set}. Put $a_i=|A_i|, z=|Z_0|$ and $r=|R|$.

For $v\in Z_0$, define $I(v)=\{i:\{u_i,u_{i+1}\}\subseteq N_U(v)\}$ and $c(v)=|I(v)|$. Moreover, we say $Z=\{v\in Z_0:N_U(v)=U\}$ is the set of global common neighbours and $g=|Z|$.
\subsection{Intrinsic cycle types and standard gaps}

Throughout this section we fix a maximal cyclic core decomposition as in above. For a set $S\subseteq V(G)$, we write
$$
        d_{2k}(S;G)=
        \bigl|\{C\subseteq G:C\cong C_{2k},\ V(C)\cap S\ne\varnothing\}\bigr|,
$$
and write $d_{2k}(v;G)=d_{2k}(\{v\};G)$ for simple.

\begin{definition}
For a $2k$-cycle $C=f_1\cdots f_{2k}$, we say its \emph{type word} $\mathbf C$ is obtained by assigning to each position exactly one of the labels $U,i(i\in[k]),Z_0,R$, according as the vertex belongs to $U,A_i(i\in[k]),Z_0,R$.

We say $f_1f_2f_3 \subseteq \mathbf C$ is a \emph{standard gap} if $f_1=f_3=U$ and $f_2=i$ for some i.
Let $J(\mathbf C)$ be the set of standard gaps of $\mathbf C$, and put
$j(\mathbf C)=|J(\mathbf C)|,d(\mathbf C)=k-j(\mathbf C)$.
The number $d(\mathbf C)$ is called the \emph{defect} of the copy.
\end{definition}

We now give some trivial observation as vertices in the extremal graph $G$ could be decompose into $U_i,A_i(i\in[k]),Z_0,R$.

\begin{lemma}\label{lem:bounded-A-neighbourhoods}
Let $G$ be an extremal graph.

If $x\in V(G)\setminus\{u_i,u_{i+1}\}$, then
$|N_G(x)\cap A_i|\le2$.

If, in addition, $x$ is adjacent to $u_i$ or $u_{i+1}$, then
$N_G(x)\cap A_i=\varnothing$.

Consequently, if $r\in R$, then $|N_G(r)\cap A_i|\le2$ for every $i\in[k]$.
\end{lemma}

\begin{proof}
If $x\sim u_i$ and $y\in N_G(x)\cap A_i$, then $x,u_i,y$ span a triangle,
contradicting $G$ being $C_3$-free. The same argument applies when
$x\sim u_{i+1}$. Hence $N_G(x)\cap A_i=\varnothing$ in that case.

Assume now that $x$ is adjacent to neither $u_i$ nor $u_{i+1}$.  If there were three distinct vertices $y_1,y_2,y_3\in N_G(x)\cap A_i$, then $\{y_1,y_2,y_3,x,u_i,u_{i+1}\}$ would span a $K_{3,3}$, contradiction! Therefore $|N_G(x)\cap A_i|\le2$.

The final assertion follows because $r\in R$ is not equal to $u_i$ or
$u_{i+1}$.
\end{proof}

\begin{lemma}\label{lem:A-class-incidences}
Let $G$ be an extremal graph. For indices $i,j\in[k]$, $e_G(A_i,A_j)=0$ if $j\in\{i-1,i,i+1\}$.
Otherwise, then $e_G(A_i,A_j)\le 4$.
\end{lemma}

\begin{proof}
If $j=i$, then any edge $xy$ with $x,y\in A_i$ forms a triangle with $u_i$.
If $j=i+1$ or $j=i-1$, then $x\in A_i$ and $y\in A_j$ have the common core
neighbour $u_{i+1}$ or $u_i$, respectively; hence $xy$ would again create a
triangle.  This proves the first assertion.

Assume now that $j\notin\{i-1,i,i+1\}$.  We show that $G[A_i,A_j]$ has matching number at most two. If it contained three disjoint edges $x_\ell y_\ell$ with $x_\ell\in A_i$ and $y_\ell\in A_j$ for $\ell=1,2,3$, then $\{x_1,x_2,x_3,y_1,y_2,y_3,u_i,u_{i+1},u_j\}$ span a $K_{3,3}$ minor, contradiction. Hence the matching number is at most two.

By Lemma~\ref{lem:bounded-A-neighbourhoods} the bipartite graph $G[A_i,A_j]$ has maximum degree at most two. A graph of maximum degree at most two is a disjoint union of paths and cycles, and in each component the number of edges is at most twice its matching number. Therefore $e_G(A_i,A_j)\le 2\nu(G[A_i,A_j])\le 4$.
\end{proof}

\subsection{Realization number of type words}
Given a type word of $2k$-cycle, we say the realization number of it is that the number of $C_{2k}$ copies whose type word equal to it. Moreover, we say the realization number of a sub type word is that the number of corresponding position path copies whose type word equal to it.

For example, the realization number of a standard gap $UA_iU$ is $|A_i|$, as the two vertices in core set is fixed and the vertex in $A_i$ has $|A_i|$ choices. We say a position $A$ is non-standard if it is not in a standard gap. We get the following lemmas:

\begin{lemma}\label{lem:bounded-defect-blocks}
The realization number of non-standard $A$-position is $O_k(1)$.
\end{lemma}

\begin{proof}
Assume that the $A$-position is $A_i$, as it is non-standard, at least one neighbouring position is a fixed vertex outside $\{u_i,u_i+1\}$. By Lemma~\ref{lem:bounded-A-neighbourhoods}, there are at most $2$ possible choices for this position.
\end{proof}

\begin{lemma}\label{lem:intrinsic-type-count}
Given a type word $\mathbf C$ of a $C_{2k}$. Then
the realization number of all A-position in $\mathbf{C}$ is at most
$c_k\prod_{i\in J(C)}a_{f_i}$, where $c_k$ is a constant only depend on $k$.
\end{lemma}

\begin{proof}
For each $i\in J$, the middle vertex of the standard gap can be chosen in $A_i$, giving at most $a_i$ choices. Distinct gaps use distinct $A$-classes, so these factors may be multiplied. Lemma~\ref{lem:bounded-defect-blocks} gives each non-standard $A$-position only provides $O_k(1)$ completions.
\end{proof}

Firstly, we count the realization number of type words only contains $U,i,Z_0$.

\begin{proposition}\label{lem:no-residual-copies}
The number of copies of $C_{2k}$ contained in
$U\cup Z_0\cup\bigcup_i A_i$ is at most
\begin{equation}
        \prod_{i=1}^k a_i
        +\sum_{v\in Z_0}\sum_{i\in I(v)}\frac{\prod_{j=1}^k a_j}{a_i}
        +c_kn^{k-2}.
\label{eq:no-residual-count}
\end{equation}
\end{proposition}

\begin{proof}
Let $C$ be a copy with no residual vertex.
If $d(\mathbf{C})=0 $, then the $k$ standard gaps already use all $k$ core vertices and $k$ vertices from the $A$-classes. Hence $C=u_1x_1u_2x_2\cdots u_kx_ku_1,x_i\in A_i$,and the number of such copies is exactly $\prod_i a_i$.

If $d(\mathbf{C})=1$. The $k-1$ standard gaps use all $k$ core vertices and $k-1$ vertices from the $A$-classes, hence there exist $v\in Z_0$ and $i\in I(v)$, such that $C= u_1x_1u_2x_2\dots u_i v u_{i+1}\cdots u_k x_k u_1$, $x_i\in A_i$. Each such pair $(v,i)$ contributes ${(\prod_{j=1}^k a_j})/{a_i}$ copies.

Every remaining copy has $d(\mathbf{C})>1$. The realization number of $U$ and $Z_0$-position are at most $O_k(1)$, as $|U|=k$ and $z=O_k(1)$.
With $a_i=n/k+o(n)$, Lemma~\ref{lem:intrinsic-type-count} gives at most $c_kn^{k-2}$ realizations numbers of all $A$-positions, which given the desired upper bound. 
\end{proof}

It remains to estimate cycles containing
at least one residual vertex.
After fixing the standard gaps,
the remaining parts of such a cycle
must pass through a comparatively small
portion of the graph. We collect
the vertices involved in these
nonstandard connections into an
auxiliary graph. Then we have the following definition and lemmas:

\begin{definition}
\label{def:auxiliary-graph-Q}
An $A$-vertex $x\in A_i$ is \emph{irregular} if it has a neighbour outside $\{u_i,u_{i+1}\}$.  Let $B^*$ be the set of all irregular $A$-vertices, and put $Q=G[U\cup Z_0\cup R\cup B^*]$.
\end{definition}

\begin{lemma}\label{lem:auxiliary-graph-size}
The auxiliary graph $Q$ satisfies
$$
        |B^*|=O_k(r),
        \qquad
        |V(Q)|=O_k(r),
        \qquad
        |E(Q)|=O_k(r).
$$
\end{lemma}

\begin{proof}
By Lemma~\ref{lem:bounded-A-neighbourhoods}, $e_G\left(R,\bigcup_iA_i\right)\le 2kr $ and, since $|Z_0|=O_k(1)$, $e_G\left(Z_0,\bigcup_iA_i\right)=O_k(1)$. There are only $O_k(1)$ pairs of $A$-classes, and Lemma~\ref{lem:A-class-incidences} gives $\sum_{1\le i<j\le k}e_G(A_i,A_j)=O_k(1)$.

Every irregular $A$-vertex is incident with at least one of these extra
edges.  Hence $|B^*|=O_k(r)$.  Since $|U|=k$ and $|Z_0|=O_k(1)$, this also
gives $|V(Q)|=O_k(r)$.  Finally, $Q$ is planar, so the planar edge bound
yields $|E(Q)|=O_k(r)$.
\end{proof}

\begin{lemma}\label{lem:residual-connector-count}
Given a type word $\mathbf C$ of a $C_{2k}$. If $R\in \mathbf C$, then the realization number of $\mathbf C$ is at most $$c_k\left(\prod_{i\in J(\mathbf C)}a_{f_i}\right)r^{d(\mathbf C)}.$$
\end{lemma}

\begin{proof}
Lemma~\ref{lem:intrinsic-type-count} gives that all $A$-position in $\mathbf C$ contributes $c_k\prod_{i\in J(C)}a_{f_i}$. While $|U|=k$ and $z=O_k(1)$, only need to estimate the contribution of $R$. Hence, all remaining nontrivial components lie in the auxiliary graph $Q$.

If $J\ne\varnothing$, the remaining nontrivial components are paths whose
endpoints are core vertices.  Every standard gap accounts for two cycle edges, so the total length of such path is $2k-2|J|=2d$. By Lemma~\ref{lem:fixed-endpoint-walk} and Lemma~\ref{lem:auxiliary-graph-size}, the number of choices for these paths is at most $(2|E(Q)|)^d=O_k(r^d)$

If $J=\varnothing$, every $A$-vertex of the copy is irregular, so the whole copy
lies in $Q$. Deleting one edge of the cycle gives a path on $2k$ vertices;
Lemma~\ref{lem:path-count} and Lemma~\ref{lem:auxiliary-graph-size} show that there are
$O_k(|E(Q)|^k)=O_k(r^k)$ copies.
\end{proof}

\begin{corollary}\label{lem:aggregate-residual-estimate}
For every sufficiently large extremal graph $G$,
$$d_{2k}(R;G)\le c_k\sum_{d=2}^k r^d n^{k-d} \le c_kr^2n^{k-2}.$$
\end{corollary}

\begin{proof}
When $d=1$, the cycle contains no vertex of $R$.
Sum the result of Lemma~\ref{lem:residual-connector-count} over all possible sets $J(\mathbf C)$. For $|J|=k-d$, $\prod_{i\in J}a_i\le n^{k-d}.$
Since $r\le n$, every summand is at most $r^2n^{k-2}$.
\end{proof}

We have now bounded the contributions
from cycles avoiding $R$ and those
meeting $R$ separately. Combining
these estimates gives the following
upper bound for the total number
of $C_{2k}$ copies.

\begin{lemma}\label{lem:residual-cycle-estimate}
For every sufficiently large extremal graph $G$,
$$\N(G,C_{2k})
\le
\prod_{i=1}^k a_i
+\sum_{v\in Z_0}\sum_{i\in I(v)}\frac{\prod_{j=1}^k a_j}{a_i}
+c_k(1+r^2)n^{k-2}.$$
\end{lemma}

\begin{proof}
The number of copies containing at least one residual vertex are bounded by
Corollary~\ref{lem:aggregate-residual-estimate}. The number of copies avoiding $R$ are
bounded by Proposition~\ref{lem:no-residual-copies}.  Since the
$O_k(n^{k-2})$ error in Proposition~\ref{lem:no-residual-copies} is absorbed by
$c_kr^2n^{k-2}$, the stated inequality follows.
\end{proof}

\section{Incidence bounds and the conclusion |Z|=2}

Recall that for $v\in Z_0$, define $I(v)=\{i:\{u_i,u_{i+1}\}\subseteq N_U(v)\}$ and $c(v)=|I(v)|$, $z=|Z_0|$ Moreover, we say $Z=\{v\in Z_0:N_U(v)=U\}$ is the set of global common neighbours and $g=|Z|$.

\begin{lemma}\label{lem:g-at-most-two}
$g\le2$.
\end{lemma}

\begin{proof}
If $Z$ contained three vertices $z_1,z_2,z_3$, then these three vertices,
together with any three vertices of the core $U$, would span a $K_{3,3}$.
This contradicts planarity.
\end{proof}

To establish equality, we need a more precise estimate on
the number of standard gaps that can be occupied by marked vertices.
The following incidence bound provides this estimate.

\begin{lemma}\label{lem:incidence-bound}
Let $q=\sum_{v\in Z_0}c(v)$. Then $q-z\le 2k-4+g$.
In particular, if $g\le1$, then $q-z\le2k-3$.
\end{lemma}

\begin{proof}
Consider $G[U,Z_0]$.
It is a planar bipartite graph, so $e(U,Z_0)\le 2(k+z)-4$.
For $v\in Z_0$, write $d_U(v)=|N_U(v)|$. 
If $v\notin Z$, then $c(v)\le d_U(v)-1$.
If $v\in Z$, then $c(v)=d_U(v)=k$. Therefore,
$$
q \le \sum_{v\in M}d_U(v)-(z-g) \le 2(k+z)-4-z+g.
$$
\end{proof}

\begin{lemma}\label{lem:partition-expansion}
With $x=n/k$,
$$
\prod_{i=1}^k a_i \le x^k-(k+z+r)x^{k-1} + O_k\bigl((1+r^2)n^{k-2}\bigr).
$$
\end{lemma}

\begin{proof}
By Theorem~\ref{thm:macro-stability} and AM--GM inequality,
$$
\prod_{i=1}^k a_i \le \left(\frac{n-k-z-r}{k}\right)^k.
$$
Since $x=n/k$, expanding this fixed-degree polynomial gives
$$
\left(x-\frac{k+z+r}{k}\right)^k = x^k-(k+z+r)x^{k-1} + O_k\bigl((k+z+r)^2x^{k-2}\bigr).
$$
Using $z+k=O_k(1)$ we have the desired inequality.
\end{proof}

To determine the number of global common
neighbours, we compare this bound with
the count supplied by the proposed
extremal construction.

\begin{lemma}\label{lem:two-global-lower-bound}
For every sufficiently large $n$, there exists a constant $c_k$ and an $n$-vertex triangle-free planar graph with at least $x^k+(k-2)x^{k-1}-c_k n^{k-2}$ copies of $C_{2k}$, where $x=n/k$.
\end{lemma}

\begin{proof}
The construction $G_{even}$ of Gy\H{o}ri and Hama Karim~\cite{GYORI202650} gives the lower bound.

Count only the cycles using either no common neighbour $z_\ell$ or exactly one such vertex in a standard gap.  With $b_i=|B_i|=x+O_k(1)$, this contributes $\prod_{i=1}^k b_i + 2\sum_{i=1}^k\prod_{j\ne i}b_j$ copies of $C_{2k}$.

Since the total size of the sets $B_i$ is $n-k-2$,
$$
\prod_{i=1}^k b_i = x^k-(k+2)x^{k-1}+O_k(n^{k-2}),
$$
and
$$
2\sum_{i=1}^k\prod_{j\ne i}b_j=2kx^{k-1}+O_k(n^{k-2}).
$$
Adding these two estimates gives the lower bound for a suitable constant $c_k$.
\end{proof}

\begin{theorem}\label{thm:two-global}
For the extremal graph, $g=2$.
\end{theorem}

\begin{proof}
By Lemma~\ref{lem:g-at-most-two}, $g\le2$.
For a contradiction, assume that there are arbitrarily large extremal graphs for which this decomposition has $g\le1$.

Combine Lemma~\ref{lem:residual-cycle-estimate} and Lemma~\ref{lem:partition-expansion}. This gives
\begin{align*}
\N(G,C_{2k}) \le x^k+\bigl(q-k-z-r\bigr)x^{k-1} +O_k\bigl(r^2n^{k-2}\bigr)+o(n^{k-1}).
\end{align*}
Since $g\le1$, Lemma~\ref{lem:incidence-bound} gives $q-z\le2k-3$ and hence $q-k-z-r\le k-3-r$.
Thus,
\begin{align*}
\N(G,C_{2k}) \le x^k+(k-3-r)x^{k-1} +O_k\bigl(r^2n^{k-2}\bigr)+o(n^{k-1}).
\end{align*}
By Theorem~\ref{thm:macro-stability}, $r=o(n)$, and therefore
$r^2n^{k-2}=o\bigl(rn^{k-1}\bigr) $.
Thus, we get that
$$
\N(G,C_{2k}) \le x^k+(k-2)x^{k-1}-(1+r)x^{k-1} + o\bigl(rn^{k-1}\bigr).
$$
For all sufficiently large $n$, this is strictly smaller than the lower bound
in Lemma~\ref{lem:two-global-lower-bound}.  This contradicts the extremality
of $G$.  Therefore $|Z|\ge2$.  Since $|Z|\le2$, it follows that $|Z|=2$.
\end{proof}

\begin{lemma}
\label{lem:no-further-marked}
For the extremal graph, $Z_0=Z$.
\end{lemma}

\begin{proof}
Let $Z=\{z_1,z_2\}$. Suppose that there is a vertex
$v\in V(G)\setminus(U\cup Z)$ with $|N_U(v)|\ge3$. Choose three distinct core
vertices $u_a,u_b,u_c\in N_U(v)$. $\{z_1,z_2,v,u_a,u_b,u_c\}$ span a copy of $K_{3,3}$, contradicting planarity. Thus no such vertex exists.
\end{proof}
 
\section{The extremal graphs and exact value}
We continue to use the notation $d_{2k}(S;G)$ from Section~5 for the number of
$C_{2k}$'s using at least one vertex of $S$, and write
$d_{2k}(v;G)=d_{2k}(\{v\};G)$ for simple.
We state the following lemma concerning plane embeddings, which is obvious and requires no proof.

\begin{lemma}\label{lem:core-subgraph-faces}
Let $G$ be a sufficiently large extremal triangle-free planar graph. Fix a plane embedding of $G$ and restrict it to the subgraph $G[U\cup Z]$, which is a copy of $K_{2,k}$ with bipartition $(Z,U)$.  Then, up to reversing the cyclic order of $U$, the faces of this embedded subgraph are bounded by $z_1u_i z_2u_{i+1}z_1,i=1,\ldots,k$.

Moreover, every vertex of $A_i$ lies in the corresponding face of this embedded subgraph.
\end{lemma}

\begin{definition}[$A_i$-replacement operation]
\label{def:A-replacement}
Let $S\subseteq V(G)\setminus(U\cup Z)$ and let $i\in[k]$.  The
$A_i$-replacement of $S$ is obtained from $G-S$ by adding $|S|$ new vertices
$x_1,\ldots,x_{|S|}$.  Each new vertex is adjacent exactly to $u_i$ and
$u_{i+1}$ and has no further incident edge.  We denote the resulting graph by
$G[S\to A_i]$.
\end{definition}

By Lemma~\ref{lem:core-subgraph-faces}, the new vertices must be inserted in the
corresponding face of the embedded subgraph $G[U\cup Z]$.  They are adjacent only to the
non-adjacent vertices $u_i$ and $u_{i+1}$, so the operation preserves
planarity and triangle-freeness.

\begin{lemma}
\label{lem:replacement-principle}
Let $G$ be a sufficiently large extremal triangle-free planar graph. Then $R=\varnothing$.
\end{lemma}

\begin{proof}
Let $G_i=G[R \to A_i]$. By Definition~\ref{def:A-replacement}, $G_i$ is an $n$-vertex triangle-free planar graph. Every copy of $C_{2k}$ in $G$ which avoids $R$ remains present in $G_i$, so at most $d_{2k}(R;G)$ copies are lost.

The replacement creates at least $\prod_{j\ne i}a_j$ new copies. Corollary~\ref{lem:aggregate-residual-estimate} therefore gives
$$\N(G_i,C_{2k})-\N(G,C_{2k}) \ge r\prod_{j\ne i}a_j-C_kr^2n^{k-2}.$$

By Theorem~\ref{thm:macro-stability}, uniformly in $i$, $a_i=n/k+o(n)$ and $r=o(n)$, so
$$
\frac{r^2n^{k-2}}{r n^{k-1}}=\frac{r}{n}=o(1).
$$
Consequently $\N(G_i,C_{2k})-\N(G,C_{2k})$ is positive for all sufficiently large $n$. This contradicts that $G$ is the extremal graph. Hence $R=\varnothing$.
\end{proof}

Let $T(a_1,\cdots,a_k)$ denote the graph constructed as follows: start with an even cycle $C_{2k}$, and blow up each vertex $v_{2i} $ into a set of size $a_i+2$, where all of these blown-up subsets share two common vertices.

\begin{lemma}\label{lem:planar-rigidity-two-global}
Let $G$ be a sufficiently large extremal triangle-free planar graph, then $G$ is exactly isomorphic to $T(a_1,\cdots,a_k)$, where $a_i=|A_i|$.
\end{lemma}

\begin{proof}
Since $R=\varnothing$ and $Z_0=Z$, the vertex set $V(G)=U\cup Z\cup A_1\cup\cdots\cup A_k$.
By definition, every vertex of $A_i$ is adjacent only to $u_i$ and $u_{i+1}$ among the core vertices in $U$. Since $z_1$ and $z_2$ are global common neighbours, the edges $z_\ell u_i$ are present for all $\ell\in\{1,2\}$ and $i\in[k]$.

There is no edge between $Z$ and $A_i$, otherwise there would form a triangle. Simiarly, there is no edge inside $A_i$, and no edge between $A_i$ and $A_{i+1}$.

It remains to exclude an edge $xy$ with $x\in A_i$ and $y\in A_j$, where $j\notin\{i-1,i,i+1\}$. By Lemma~\ref{lem:core-subgraph-faces}, every vertex of $A_i$ lies in the face of $G[U\cup Z]$ $F_i=z_1u_i z_2u_{i+1}z_1$.  The interiors of distinct faces are disjoint. Hence there is no edge between $A_i$ and $A_j$ when $j\notin\{i-1,i,i+1\}$.

All possible extra edges have now been excluded. Thus the only edges of $G$ are the edges $z_\ell u_i$ and the edges from $A_i$ to $u_i,u_{i+1}$.
\end{proof}

For the next lemma, put
$$
P_i=\prod_{j\neq i}a_j ,\qquad P_{pq}=\prod_{\ell\notin\{p,q\}}a_\ell \qquad (p\ne q).
$$

\begin{lemma}\label{lem:cycle-formula-T}
For the graph $T(a_1,\ldots,a_k)$, we have
$$\N\bigl(T(a_1,\ldots,a_k),C_{2k}\bigr) =
\prod_{i=1}^k a_i + 2\sum_{i=1}^k P_i + \sum_{1\le p<q\le k}\lambda_{pq}P_{pq},$$
where $\lambda_{pq}=2$ when $p$ and $q$ are cyclically consecutive and $\lambda_{pq}=4$ otherwise.
\end{lemma}

\begin{proof}
The graph $T(a_1,\ldots,a_k)$ is bipartite with one part $U$ and the other part
$Z\cup A_1\cup\cdots\cup A_k$.  Hence every copy of $C_{2k}$ uses exactly $k$
vertices from $U$.  Since $|U|=k$, every copy uses all core vertices.

We split the count according to how many vertices of $Z=\{z_1,z_2\}$ lie on the
cycle.  
If no vertex of $Z$ is used, then every standard gap is occupied by an $A$-vertex, so the number of cycles is $\prod_{i=1}^k a_i$.
If exactly one vertex of $Z$ is used, then this vertex replaces exactly one standard gap.  There are two choices for this vertex and, for each missing gap $i$, the remaining $A$-vertices can be chosen in $P_i$ ways. This gives $2\sum_{i=1}^k P_i$ copies of $C_{2k}$.

It remains to count cycles using both vertices of $Z$.  Such a cycle omits exactly two standard gaps, say $p$ and $q$, and chooses one vertex from every other $A$-class; this contributes $P_{pq}$ choices.  After these choices are fixed, the selected $A$-vertices form the two standard core paths obtained from the cyclic core by deleting the gaps $p$ and $q$. The two vertices of $Z$ must connect the endpoints of these paths. If the two missing gaps are cyclically consecutive, there are exactly two resulting cycles; if they are not cyclically consecutive, there are exactly four resulting cycles. Thus the contribution is $\lambda_{pq}P_{pq}$ with $\lambda_{pq}\in\{2,4\}$. Summing over all unordered pairs $\{p,q\}$ proves the formula.
\end{proof}

The leading term in the exact formula
suggests that the class sizes should
be as equal as possible. The next
lemma makes this observation rigorous
by showing that transferring a vertex
from a larger class to a smaller one
increases the cycle count whenever
their sizes differ by at least two.

\begin{lemma}
\label{lem:discrete-smoothing}
Let $T(a_1,\ldots,a_k)$ arise from a sufficiently large extremal graph. Then
$
|a_i-a_j|\le1
$
for all $i,j\in[k]$.
\end{lemma}

\begin{proof}
Suppose, for a contradiction, that $a_p\ge a_q+2$ for some $p$ and $q$. Define a new size vector $a'_1,\ldots,a'_k$ by $a'_p=a_p-1,a'_q=a_q+1,a'_\ell=a_\ell(\ell\ne p,q)$. The graph $T(a'_1,\ldots,a'_k)$ is still an $n$-vertex triangle-free planar graph.

As $n$ sufficiently large, 
\begin{align*}
&\ \N\big(T(a'_1,\ldots,a'_k),C_{2k}\big)-\N\big(T(a_1,\ldots,a_k),C_{2k}\big)\\
&=\big(\prod_i a'_i-\prod_i a_i\big)+2\sum_{i}(P'_i-P_i)+O(n^{k-3})\\
&= (a_p-a_q-1)P_{pq} +2(a_p-a_q-1)\sum_{\ell\ne p,q}\prod_{m\notin\{p,q,\ell\}}a_m+O(n^{k-3})>0,
\end{align*}
which contradicting that $G$ is the extremal graph. Therefore no such pair $p$ and $q$ exists, and all class sizes differ by at most $1$.
\end{proof}

\begin{lemma}[Optimal cyclic arrangement of balanced classes]
\label{lem:optimal-balanced-arrangement}
Let $N=n-k-2=kq+r$, where $0\le r<k$. Among all balanced vectors
$(a_1,\ldots,a_k)$ with $a_i\in\{q,q+1\}$, exactly $r$ entries equal to
$q+1$, and $k-r$ entries equal to $q$, the value $\N\bigl(T(a_1,\ldots,a_k),C_{2k}\bigr)$
is maximized precisely when the larger classes can and must be chosen pairwise non-consecutive if $r\le k/2$; otherwise, the smaller classes can and must be chosen pairwise non-consecutive.
\end{lemma}

\begin{proof}
For balanced vectors, $\N\bigl(T(a_1,\ldots,a_k),C_{2k}\bigr)$ only differ at $\sum_{1\le p<q\le k}\lambda_{pq}P_{pq}$.
Using the more precise form of Lemma~\ref{lem:cycle-formula-T}, we may write
$$
\sum_{1\le p<q\le k}\lambda_{pq}P_{pq}
=
4\sum_{1\le p<q\le k}P_{pq}
-2\sum_{i=1}^k P_{i,i+1}.
$$
Thus, among balanced vectors, maximizing $\N(T(a_1,\ldots,a_k),C_{2k})$ is equivalent to minimizing $\sum_{i=1}^k P_{i,i+1}$. Therefore,  $\N$ is maximized precisely when the larger classes can and must be chosen pairwise non-consecutive if $r\le k/2$; otherwise, the smaller classes can and must be chosen pairwise non-consecutive.
\end{proof}

Thus, we prove the Theorem~\ref{thm:main}.

\section*{Acknowledgements}
	This work was supported by the National Key R\&D Program of China under Grant 2023YFA1009602 and the Key Program of the National Natural Science Foundation of China (NSFC) under Grant No. 12231018.
    
\section*{Declaration on the use of AI}
    During the preparation of this manuscript, ChatGPT (OpenAI, GPT-5.6) was used to assist with routine mathematical calculations. All AI-assisted calculations were independently verified by the authors. The authors take full responsibility for the accuracy and integrity of the manuscript.
\bibliographystyle{abbrv}
\bibliography{main}

\end{document}